\documentclass[submission]{FPSAC2027}
\makeatletter\long\gdef\@firsthead{}\makeatother

\usepackage{booktabs}
\usepackage{tikz}
\usetikzlibrary{calc,intersections}
\definecolor{accent}{RGB}{204,85,0}

\newtheorem{theorem}{Theorem}[section]
\newtheorem{proposition}[theorem]{Proposition}
\newtheorem{lemma}[theorem]{Lemma}

\theoremstyle{definition}
\newtheorem{definition}[theorem]{Definition}
\newtheorem{conjecture}[theorem]{Conjecture}

\newtheorem{question}[theorem]{Question}
\crefname{question}{Question}{Questions}

\newcommand{\F}{\mathbb{F}}
\newcommand{\R}{\mathbb{R}}

\newcommand{\cB}{\mathcal{B}}

\DeclareMathOperator{\chr}{char}
\DeclareMathOperator{\sign}{sign}

\title[Orientable matroids representable only in characteristic \texorpdfstring{$p$}{p}]{Orientable matroids representable only in characteristic \texorpdfstring{$p$}{p}}

\author[Santiago Morales]{Santiago Morales\thanks{\href{mailto:moralesduarte@ucdavis.edu}{moralesduarte@ucdavis.edu}; \href{https://smoralesduarte.github.io}{smoralesduarte.github.io}}}
\address{Graduate Group in Applied Mathematics, University of California, Davis, USA}

\received{\today}

\abstract{Since Whitney's founding paper, one of the main goals of matroid research has been to characterize when a matroid can be represented. Let $p$ be a prime number; we construct a new class of orientable matroids that is representable only in characteristic $p$. In particular, these matroids cannot be assigned coordinates in the real numbers, or in any other field of characteristic zero. The construction disproves a longstanding conjecture of Brylawski and a 2018 conjecture of Campbell. We also give examples of these matroids for $p \in \{2,5,7,11,13\}$.}

\keywords{orientable matroid, representable matroids, finite fields, characteristic set, spike}

\begin{document}

\maketitle

\section{Introduction}

\begin{flushright}
\begin{minipage}{0.72\textwidth}
\emph{The fundamental question of completely characterizing systems which represent matrices is left unsolved.}
\par\smallskip
\hfill--- Hassler Whitney, 1935~\cite{Whitney1935}
\end{minipage}
\end{flushright}

Which matroids come from vectors? Whitney defined matroids in 1935 to capture the abstract properties of linear dependence~\cite{Whitney1935}. A matroid is \emph{representable} over a field $F$ if we can assign a vector over $F$ to each element so that a set is independent exactly when its vectors are linearly independent.

Representability is hard both to characterize and to decide. V\'amos showed that no natural finite list of axioms characterizes representability~\cite{Vamos1978,MNW2018}. Representability over $\R$ is NP-hard to decide~\cite{Mnev1988,Shor1991} and has no finite list of excluded minors~\cite{MNW2009}.

\emph{Oriented matroids} are a combinatorial abstraction of vector configurations over the reals. They record which sets of vectors are dependent and also the signs of the coefficients in each minimal linear dependence. Bland and Las Vergnas~\cite{BlandLasVergnas1978}, and independently Folkman and Lawrence~\cite{FolkmanLawrence1978}, introduced them in 1978. A matroid is \emph{orientable} if it is the underlying matroid of an oriented matroid.

Every matroid that comes from vectors in $\R$ is orientable and representable over some field. Does the converse hold, at least in characteristic zero? Brylawski conjectured that it does.

\begin{conjecture}[Brylawski; see {\cite[Exercise~7.44*]{BLSWZ1999}}]\label{conj:brylawski}
Let $M$ be an orientable matroid that is representable over a finite field. Then $M$ is representable over some field of characteristic zero.
\end{conjecture}

In this paper, we disprove this conjecture. Whittle suggested a stronger conjecture in 2017.

\begin{conjecture}[Whittle; see {\cite[Conjecture~6.0.1]{Campbell2020}}]\label{q:whittle}
A matroid is real-representable if and only if it is orientable and representable over some field.
\end{conjecture}

In 2018, Campbell and Geelen disproved this conjecture: there is an orientable matroid that is representable over $\mathbb{C}$ but not over $\R$~\cite{Campbell2018},~\cite[Theorem~6.0.2]{Campbell2020}. Campbell then conjectured the following strengthening of \cref{conj:brylawski}.

\begin{conjecture}[Campbell; see {\cite{Campbell2018}}, {\cite[Conjecture~6.3.5]{Campbell2020}}]\label{conj:campbell}
Let $M$ be an orientable matroid that is representable over some field. Then $M$ is representable over $\mathbb{C}$.
\end{conjecture}

For every prime $p$, we give a counterexample to both conjectures.

\begin{theorem}\label{thm:main}
For every prime $p$, there is an orientable matroid $M_p$ that is representable in characteristic $p$ and in no other characteristic. It has rank $2p+2$ and $4p+5$ elements, and it is representable over the field $\F_{p^{p+2}}$ with $p^{p+2}$ elements.
\end{theorem}

We construct $M_p$ starting from Lazarson's matroid $L_p$~\cite{Lazarson1958}, a spike~\cite{WuSun2006} that is representable only in characteristic $p$. The dependent transversals of $M_p$ are those of $L_p$, with each leg doubled (\cref{fig:fano}); we call this construction \emph{doubling}. It is orientable, because it is obtained from a real-representable spike by relaxations.

\begin{theorem}[Doubling]\label{thm:double}
Let $N$ be a spike with $s$ legs (\cref{def:spikes,def:transversal}) that is representable over some field and has a dependent transversal. Then there is an orientable spike with $2s$ legs that is representable in exactly the same characteristics as $N$.
\end{theorem}

The rest of the paper proves \cref{thm:main,thm:double}. \Cref{sec:spikes} shows that relaxation preserves orientability and that a spike is determined by its dependent transversals. \Cref{sec:main} works out the case $p=2$, and then proves \cref{thm:double} and builds $M_p$. \Cref{sec:small} gives the first examples we found, over quadratic extensions, for $p=5,7,11,13$, and \cref{sec:questions} ends with open questions.

\section*{AI disclosure}

This paper substantially benefited from the use of LLMs.

Campbell used relaxations of swirls to build orientable matroids that are not real-representable~\cite{Campbell2020}. The ideas of relaxing the dependent transversals of spikes instead of swirls, and of searching for the parameters of such spikes with a SAT solver, are mine. With the help of Claude Code (model Claude Opus~4.5 and later Opus~5.5), I coded a SAT solver that computes parameters of a spike in characteristic~$5$ which resulted in the first counterexample. I then asked Claude to generalize it to other characteristics. Encoding the parameters over $\F_{p^2}$ exactly, the SAT solver found the examples for $p=5,7,11,13$ in \cref{sec:small}.

Looking at these examples, I conjectured that there is a counterexample in every characteristic. Through prolonged conversations with OpenAI GPT-5.5 and later GPT-6, I found the proof for every prime~$p$. Claude Fable 5.2 found that my construction of $M_p$ was related to Lazarson's matroid.

I also used Claude Code Opus 5.5 to proofread my original text. 

\section{Preliminaries}\label{sec:spikes}

\begin{definition}[Matroids; see {\cite[Chapter~1]{Oxley2011}}]\label{def:matroid}
A \emph{matroid} $M$ on a finite set $E$ is a family $\cB(M)$ of subsets of $E$, the \emph{bases}, such that
\begin{enumerate}[label=\textup{(\roman*)},nosep]
 \item $\cB(M)$ is nonempty, and
 \item if $B_1,B_2\in\cB(M)$ and $a\in B_1\setminus B_2$, then $(B_1\setminus\{a\})\cup\{b\}\in\cB(M)$ for some $b\in B_2\setminus B_1$.
\end{enumerate}
Subsets of bases are \emph{independent}, and other sets are \emph{dependent}. A \emph{circuit} is a minimal dependent set. The \emph{rank} $r(A)$ of $A\subseteq E$ is the size of a largest independent subset of $A$, and $r(M)=r(E)$. A set $A$ \emph{spans} $e$ if $r(A\cup\{e\})=r(A)$. A \emph{hyperplane} is a maximal set of rank $r(M)-1$.
\end{definition}

\begin{definition}[Chirotopes; see {\cite[Section~3.5 and Theorem~3.6.2]{BLSWZ1999}}]\label{def:chirotope}
Let $E$ be a finite set and $r\geq 1$. A \emph{chirotope} of rank $r$ on $E$ is a map $\chi\colon E^r\to\{-1,0,1\}$ such that
\begin{enumerate}[label=\textup{(\roman*)},nosep]
 \item $\chi$ is not identically zero, and it is alternating;
 \item the sets $\{x_1,\ldots,x_r\}$ with $\chi(x_1,\ldots,x_r)\neq 0$ are the bases of a matroid, the \emph{underlying matroid} of $\chi$;
 \item (\emph{three-term Grassmann--Pl\"ucker relations}) for all $X\in E^{r-2}$ and $y_1,\ldots,y_4\in E$, where $X=(x_1,\ldots,x_{r-2})$, the set
 \[
  \{\chi(X,y_1,y_2)\,\chi(X,y_3,y_4),\;-\chi(X,y_1,y_3)\,\chi(X,y_2,y_4),\;\chi(X,y_1,y_4)\,\chi(X,y_2,y_3)\}
 \]
 either contains both $-1$ and $1$, or equals $\{0\}$.
\end{enumerate}
An \emph{oriented matroid} is given by a chirotope up to sign, and a matroid is \emph{orientable} if it is the underlying matroid of a chirotope.
\end{definition}

\subsection{Circuit-hyperplane relaxation preserves orientability}

A simple way to change a matroid is to declare one of its dependent sets a basis. The result is again a matroid when that set is a circuit-hyperplane.

\begin{definition}[Relaxation; see {\cite[Proposition~1.5.14]{Oxley2011}}]\label{def:relax}
Let $M$ be a matroid. A \emph{circuit-hyperplane} of $M$ is a circuit that is also a hyperplane; it has $r(M)$ elements. If $H$ is a circuit-hyperplane of $M$, then $\cB(M)\cup\{H\}$ is the set of bases of a matroid. We say that this matroid is obtained from $M$ by \emph{relaxing}~$H$.
\end{definition}

Relaxation keeps orientability (\cref{thm:EM}), but not necessarily representability. Campbell relaxed swirls to build orientable matroids that are not real-representable~\cite[Theorem~6.2.2]{Campbell2020}; we relax spikes. A set $H$ of $r(M)$ elements is a circuit-hyperplane exactly when $H$ is not a basis but every set $(H\setminus\{h\})\cup\{e\}$ with $e\notin H$ is a basis. So after we relax $H$, the other circuit-hyperplanes are still circuit-hyperplanes, and we can relax several of them, one at a time.

\begin{theorem}[Edmonds--Mandel; see {\cite[Theorem~6.1.1]{Campbell2020}}]\label{thm:EM}
Let $M$ be an orientable matroid, and let $H$ be a circuit-hyperplane of $M$. Then the matroid obtained from $M$ by relaxing $H$ is orientable.
\end{theorem}

\begin{proof}
Let $r=r(M)$, let $\chi$ be a chirotope with underlying matroid $M$, fix an ordering $(h_1,\ldots,h_r)$ of $H$, and let $\chi'$ agree with $\chi$, except that $\chi'(h_{\sigma(1)},\ldots,h_{\sigma(r)})=\sign\sigma$ for every permutation $\sigma$. Then $\chi'$ is not identically zero, it is alternating, and it is nonzero exactly on the orderings of the bases of the relaxed matroid. So it suffices to check the three-term Grassmann--Pl\"ucker relations, \cref{def:chirotope}(iii), for $\chi'$.

Relations with a repeated element hold for every alternating map, so we may assume that all elements are distinct. The relations hold for $\chi$, so we only check those in which $H$ appears. They are symmetric in $y_1,y_2,y_3,y_4$, up to an overall sign, so we may assume that $H=\{x_1,\ldots,x_{r-2},y_1,y_2\}$. Then each set $\{x_1,\ldots,x_{r-2},y_i,y_j\}$ with $i\in\{1,2\}$ and $j\in\{3,4\}$ is obtained from $H$ by one swap, so it is a basis of $M$. Hence the last two products are nonzero and the same for $\chi$ and $\chi'$, and they have opposite signs, because the first product vanishes for $\chi$.
\end{proof}

\subsection{Spikes and zero-sum sets}

We represent a spike by one nonzero parameter for each leg $\{a_i,b_i\}$. The spike depends only on which sets of legs have parameters that sum to zero (\cref{lem:form}). From these sets, we read off orientability (\cref{lem:relax}) and the characteristic (\cref{prop:identity}).

\begin{definition}[Spikes; see {\cite{WuSun2006}}]\label{def:spikes}
Let $n\geq 3$ and $E_n=\{t,a_1,b_1,\ldots,a_n,b_n\}$. An \emph{$n$-spike with tip $t$} is a matroid of rank $n$ on $E_n$ such that
\begin{itemize}[nosep]
 \item each set $\ell_i=\{t,a_i,b_i\}$ is a circuit, and
 \item for $1\leq k<n$, the union of any $k$ of the sets $\ell_i$ has rank $k+1$.
\end{itemize}
The set $\{a_i,b_i\}$ is the $i$th \emph{leg}.
\end{definition}

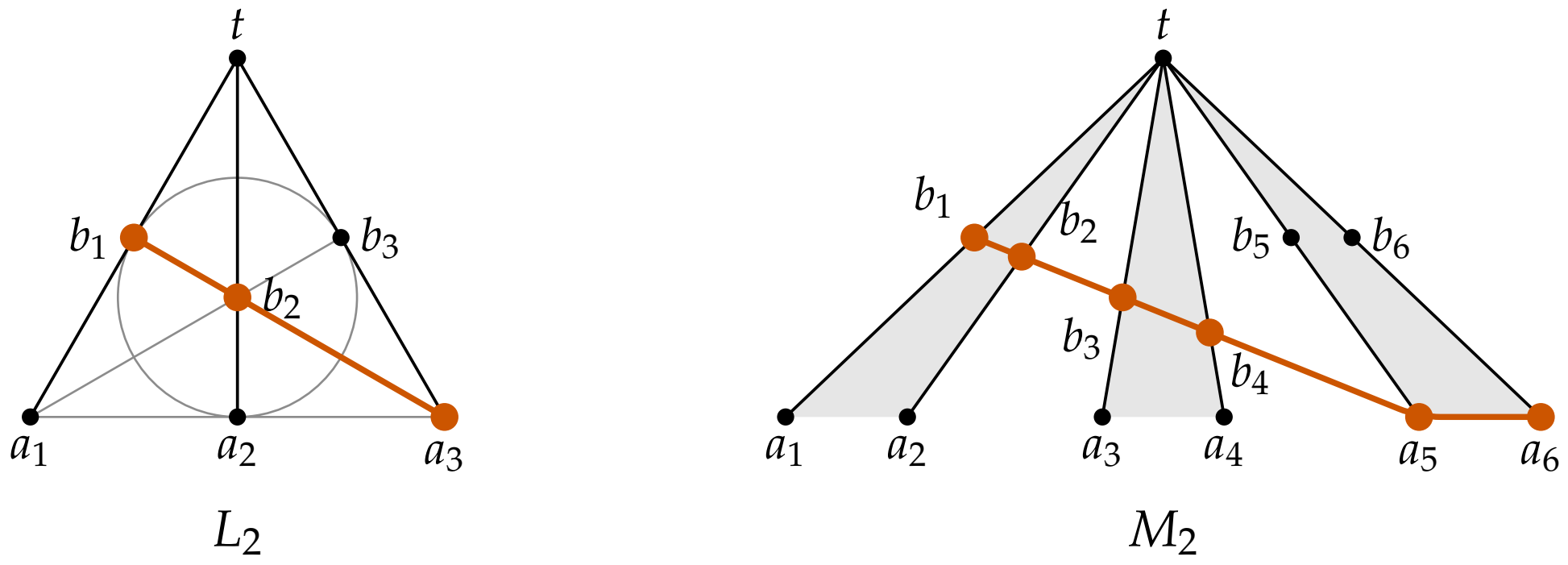
\begin{figure}[ht]
\centering
\begin{tikzpicture}[x=1cm,y=1cm,
  pt/.style={circle,fill=black,inner sep=0pt,minimum size=4pt},
  hl/.style={circle,fill=accent,inner sep=0pt,minimum size=6.5pt},
  every label/.style={font=\small,inner sep=2pt},
  leg/.style={line width=0.7pt},
  dep/.style={line width=0.5pt,black!45},
  hlline/.style={line width=1.4pt,accent}]
  \begin{scope}
    \def\s{1.7}
    \pgfmathsetmacro{\h}{\s*sqrt(3)}
    \coordinate (t)  at (0,\h);
    \coordinate (a1) at (-\s,0);
    \coordinate (a2) at (0,0);
    \coordinate (a3) at (\s,0);
    \coordinate (b1) at ({-\s/2},{\h/2});
    \coordinate (b2) at (0,{\h/3});
    \coordinate (b3) at ({\s/2},{\h/2});
    \draw[dep] (a1) -- (a3);
    \draw[dep] (b2) circle ({\h/3});
    \draw[dep] (a1) -- (b3);
    \draw[hlline] (a3) -- (b1);
    \draw[leg] (t) -- (a1);  \draw[leg] (t) -- (a2);  \draw[leg] (t) -- (a3);
    \node[pt,label=above:{$t$}] at (t) {};
    \node[pt,label=below:{$a_1$}] at (a1) {};
    \node[pt,label=below:{$a_2$}] at (a2) {};
    \node[hl,label=below:{$a_3$}] at (a3) {};
    \node[hl,label=left:{$b_1$}]  at (b1) {};
    \node[hl,label=right:{$b_2$}] at (b2) {};
    \node[pt,label=right:{$b_3$}] at (b3) {};
    \node at (0,-0.95) {$L_2$};
  \end{scope}
  \begin{scope}[xshift=7.6cm]
    \pgfmathsetmacro{\H}{1.7*sqrt(3)}
    \coordinate (t) at (0,\H);
    \coordinate (e1) at (-3.1,0); \coordinate (e4) at (-2.1,0);
    \coordinate (e2) at (-0.5,0); \coordinate (e5) at ( 0.5,0);
    \coordinate (e3) at ( 2.1,0); \coordinate (e6) at ( 3.1,0);
    \fill[black!10] (t) -- (e1) -- (e4) -- cycle;
    \fill[black!10] (t) -- (e2) -- (e5) -- cycle;
    \fill[black!10] (t) -- (e3) -- (e6) -- cycle;
    \foreach \i in {1,...,6} \draw[leg,name path=r\i] (t) -- (e\i);
    \coordinate (b1) at ($(t)!0.5!(e1)$);
    \path[name path=L] (b1) -- (e3);
    \path[name intersections={of=L and r4,by=b4}];
    \path[name intersections={of=L and r2,by=b2}];
    \path[name intersections={of=L and r5,by=b5}];
    \coordinate (b3) at ($(t)!0.5!(e3)$);
    \coordinate (b6) at ($(t)!0.5!(e6)$);
    \draw[hlline,rounded corners=5pt] (b1) -- (e3) -- (e6);
    \node[pt,label=above:{$t$}] at (t) {};
    \node[hl,label=above left:{$b_1$}]                  at (b1) {};
    \node[hl,label={[label distance=3pt]10:{$b_2$}}]     at (b4) {};
    \node[hl,label=below left:{$b_3$}]                  at (b2) {};
    \node[hl,label=below right:{$b_4$}]                 at (b5) {};
    \node[pt,label=left:{$b_5$}]                        at (b3) {};
    \node[pt,label=right:{$b_6$}]                       at (b6) {};
    \node[pt,label=below:{$a_1$}] at (e1) {};
    \node[pt,label=below:{$a_2$}] at (e4) {};
    \node[pt,label=below:{$a_3$}] at (e2) {};
    \node[pt,label=below:{$a_4$}] at (e5) {};
    \node[hl,label=below:{$a_5$}] at (e3) {};
    \node[hl,label=below:{$a_6$}] at (e6) {};
    \node at (0,-0.95) {$M_2$};
  \end{scope}
\end{tikzpicture}
\caption{Left: the Fano plane $L_2$ as a spike with tip $t$; the four lines not through $t$ are its dependent transversals. Right: a sketch of $M_2$, which replaces each leg $i$ of $L_2$ by the legs $2i-1$ and $2i$ (shaded). The dependent transversal $T_{\{1,2\}}=\{b_1,b_2,a_3\}$ of $L_2$ becomes the dependent transversal $T_{\{1,2,3,4\}}=\{b_1,b_2,b_3,b_4,a_5,a_6\}$ of $M_2$ (highlighted).}
\label{fig:fano}
\end{figure}

\begin{definition}[Transversals]\label{def:transversal}
A \emph{transversal} of an $n$-spike is a set with one element from each leg. For $S\subseteq[n]=\{1,\ldots,n\}$, the transversal
\[
 T_S=\{b_i:i\in S\}\cup\{a_i:i\notin S\}
\]
chooses $b_i$ on the legs in $S$ and $a_i$ on the other legs. For example, $T_\varnothing=\{a_1,\ldots,a_n\}$ (see also \cref{fig:fano}).
\end{definition}

\begin{definition}[The spike $M_K(x)$; see {\cite[Section~2.2.1]{Campbell2020}}]\label{def:MKx}
Let $n\geq 3$, let $K$ be a field, and let $x=(x_1,\ldots,x_n)\in(K^\times)^n$, where $K^\times=K\setminus\{0\}$. We define a matroid $M_K(x)$ on $E_n$. With $e_1,\ldots,e_n$ the standard basis of $K^n$, consider the $2n+1$ vectors
\begin{equation}\label{eq:columns}
 t=e_n,\qquad a_i=e_i\ \ (i<n),\qquad
 a_n=-\sum_{i<n}e_i,\qquad b_i=a_i+x_it.
\end{equation}
Only the vectors $b_i$ depend on $x$: the scalar $x_i$ places $b_i$ on the line through $t$ and $a_i$. The matroid $M_K(x)$ is the matroid of these vectors: a set of elements is independent exactly when its vectors are linearly independent.
\end{definition}

The matroid $M_K(x)$ is an $n$-spike with tip $t$. Each $\ell_i$ is a circuit, because $b_i=a_i+x_it$ with $x_i\neq 0$, and any $k<n$ of the sets $\ell_i$ span $t$ and $k$ of the vectors $a_i$, so their union has rank $k+1$. The transversal $T_\varnothing=\{a_1,\ldots,a_n\}$ is dependent, because $a_1+\cdots+a_n=0$.

\begin{definition}[Zero-sum sets]\label{def:zerosum}
For a vector $x\in K^n$ and $S\subseteq[n]$, write $x(S)=\sum_{i\in S}x_i$. If $x\in(K^\times)^n$, we call $S$ a \emph{zero-sum set} of $x$ if $x(S)=0$. The empty set is a zero-sum set of every $x$.
\end{definition}

Zero-sum sets record the dependent transversals.

\begin{lemma}[Zero-sum sets determine the spike; compare {\cite[Section~2.2.1]{Campbell2020}}]\label{lem:form}
Let $n\geq 3$, let $K$ and $F$ be fields, and let $x\in(K^\times)^n$ and $x'\in(F^\times)^n$. Then $M_K(x)=M_F(x')$ if and only if $x$ and $x'$ have the same zero-sum sets. More precisely, a set $B$ of $n$ elements is a basis of $M_K(x)$ if and only if
\begin{enumerate}[label=\textup{(\alph*)},nosep]
\item $B$ is not a transversal and meets at least $n-1$ legs; or
\item $B=T_S$ with $x(S)\neq 0$.
\end{enumerate}
\end{lemma}

\begin{proof}
Let $\pi\colon K^n\to K^{n-1}$ forget the last coordinate. Then $\pi(t)=0$ and $\pi(b_i)=\pi(a_i)$, and any $n-1$ of the vectors $\pi(a_1),\ldots,\pi(a_n)$ form a basis of $K^{n-1}$.

\emph{(a)} Let $B$ be a set of $n$ elements that is not a transversal. If $t\notin B$, then $B$ contains a whole leg $\{a_i,b_i\}$, because it is not a transversal, and so it spans $t=(b_i-a_i)/x_i$. So $t$ is always in the span of $B$, and $B$ is a basis exactly when $\pi(B)$ spans $K^{n-1}$, that is, when $B$ meets at least $n-1$ legs.

\emph{(b)} The vectors of $T_S$ sum to $x(S)\,t$, so $T_S$ is dependent if $x(S)=0$. Conversely, apply $\pi$ to a nontrivial linear relation among the vectors of $T_S$. Since $\pi(a_1)+\cdots+\pi(a_n)=0$ and any $n-1$ of these vectors are independent, all coefficients are equal to some $\lambda\neq 0$. So the relation reads $\lambda\,x(S)\,t=0$, and $x(S)=0$.

The first claim follows, because condition (a) does not depend on $K$ or $x$, and by (b), $S$ is a zero-sum set of $x$ exactly when $T_S$ is not a basis.
\end{proof}

\begin{lemma}[Representations of spikes]\label{lem:rep}
Let $N$ be an $n$-spike with tip $t$ in which $T_\varnothing=\{a_1,\ldots,a_n\}$ is dependent. If $N$ is representable over a field $F$, then $N=M_F(y)$ for some $y\in(F^\times)^n$. In particular, $F$ represents $M_K(x)$ if and only if some $x'\in(F^\times)^n$ has the same zero-sum sets as $x$.
\end{lemma}

\begin{proof}
Since $N$ has rank $n$, it is represented by vectors in $F^n$. We bring them into the form~\eqref{eq:columns}. For each $i$, the set $\{t\}\cup\{a_j:j\neq i\}$ spans the $n-1$ circuits $\ell_j$ with $j\neq i$, whose union has rank $n$, so it is a basis. Hence any $n-1$ of the vectors $a_1,\ldots,a_n$ are independent, and $t$ is not in their span. Since $T_\varnothing$ is dependent, there is a relation $c_1a_1+\cdots+c_na_n=0$, and every $c_i\neq 0$, so we can scale $a_1,\ldots,a_n$ so that $a_1+\cdots+a_n=0$. A change of coordinates sends the basis $a_1,\ldots,a_{n-1},t$ to $e_1,\ldots,e_n$. Since $\{t,a_i,b_i\}$ is a circuit, $b_i=\mu a_i+\nu t$ with $\mu,\nu\neq 0$. Scaling $b_i$ gives $b_i=a_i+y_it$ with $y_i\neq 0$. So $N=M_F(y)$.

For the last claim, apply the first claim to $N=M_K(x)$, and use \cref{lem:form}.
\end{proof}

\begin{definition}[Balanced sets]\label{def:balanced}
Let $m\geq 2$. A set $S\subseteq[2m]$ is \emph{balanced} if it has as many odd elements as even elements.
\end{definition}

All our examples are relaxations of one real spike. Let $\beta=(1,-1,1,-1,\ldots,1,-1)\in\R^{2m}$, so that $\beta_i=1$ for odd $i$ and $\beta_i=-1$ for even $i$. Taking $K=\R$ and $x=\beta$ in \cref{def:MKx} gives the real spike $M_\R(\beta)$. The zero-sum sets of $\beta$ are exactly the balanced sets, so the dependent transversals of $M_\R(\beta)$ are the sets $T_S$ with $S$ balanced.

\begin{lemma}[Orientability by relaxation]\label{lem:relax}
Let $m\geq 2$, let $K$ be a field, and let $\alpha\in(K^\times)^{2m}$. Suppose that every zero-sum set of $\alpha$ is balanced (\cref{def:balanced}). Then we obtain $M_K(\alpha)$ from the real spike $M_\R(\beta)$ by relaxing the circuit-hyperplanes $T_S$, for the balanced sets $S$ that are not zero-sum sets of $\alpha$. In particular, $M_K(\alpha)$ is orientable.
\end{lemma}

\begin{proof}
By \cref{lem:form}, the bases of $M_K(\alpha)$ are the bases of $M_\R(\beta)$ together with the sets $T_S$ of the statement. Each such $T_S$ is a circuit-hyperplane of $M_\R(\beta)$. Indeed, $T_S$ is not a basis. Swap an element of $T_S$, on the leg $i$, for an element $e\notin T_S$. If $e$ lies on the leg $i$, we get $T_{S\triangle\{i\}}$, a basis by \cref{lem:form}(b), because $\beta(S\triangle\{i\})=\pm 1$. Otherwise, we get a set that is not a transversal and meets every leg except the leg $i$, a basis by \cref{lem:form}(a). We relax these sets one at a time. The real spike $M_\R(\beta)$ is orientable, and \cref{thm:EM} keeps orientability at each step.
\end{proof}

To show that a spike is representable only in characteristic $p$, we find an integer identity among its zero-sum sets.

\begin{proposition}[An identity that forces characteristic $p$]\label{prop:identity}
Let $K$ be a field, let $\alpha\in(K^\times)^n$ with $n\geq 3$, and let $p$ be a prime. Suppose that
\begin{equation}\label{eq:identity}
 p\,x(S_0)=\sum_{j=1}^q c_j\,x(S_j)
\end{equation}
for every vector $x$, where the $c_j$ are integers, the $S_j$ are zero-sum sets of $\alpha$, and $S_0$ is not. Then every field that represents $M_K(\alpha)$ has characteristic $p$.
\end{proposition}

\begin{proof}
Let $F$ be a field that represents $M_K(\alpha)$. By \cref{lem:rep}, some $x'\in(F^\times)^n$ has the same zero-sum sets as $\alpha$. For $x=x'$, the right side of~\eqref{eq:identity} vanishes, so $p\,x'(S_0)=0$. Since $x'(S_0)\neq 0$, we get $p\cdot 1_F=0$, hence $\chr F=p$.
\end{proof}

\section{An orientable matroid representable only in characteristic \texorpdfstring{$p$}{p}}\label{sec:main}

We first work out the case $p=2$, which shows the whole argument on a small example.

As Wu and Sun observed~\cite{WuSun2006}, \emph{Lazarson's matroid}~\cite{Lazarson1958} is the spike $L_p=M_{\F_p}(1,\ldots,1)$ with $s=p+1$ legs, for a prime $p$. So $S\subseteq[s]$ is a zero-sum set exactly when $p$ divides $|S|$, and the dependent transversals of $L_p$ are the sets $T_S$ with $|S|=0$ or $|S|=p$.

The matroid $L_p$ is representable only in characteristic $p$. Indeed, each set $[s]\setminus\{i\}$ has $p$ elements, so it is a zero-sum set, while $[s]$ is not. Each $i\in[s]$ lies in exactly $p$ of these sets, so
\begin{equation}\label{eq:pY}
 p\,x([s])=\sum_{i=1}^{s}x([s]\setminus\{i\})
\end{equation}
for every vector $x$, and \cref{prop:identity} shows that every field representing $L_p$ has characteristic $p$.

But $L_p$ need not be orientable: $L_2$ is the Fano plane (\cref{fig:fano}). To fix this, we double the legs: in an extension field, we split each parameter into two, so that every zero-sum set becomes balanced.

\subsection{The case \texorpdfstring{$p=2$}{p=2}}\label{ex:smallest}

The Fano plane $L_2=M_{\F_2}(1,1,1)$ has zero-sum sets $\varnothing$, $\{1,2\}$, $\{1,3\}$, and $\{2,3\}$. To double it, let $K=\F_2[z]/(z^4+z+1)\cong\F_{16}$, and split each parameter $1$ into a pair that sums to $1$:
\[
 \alpha=(z,\,1+z,\;z^2,\,1+z^2,\;z^3,\,1+z^3),\qquad M_2=M_K(\alpha).
\]
The legs $2i-1$ and $2i$ form a pair. The spike $M_2$ has $6$ legs, rank $6$, and $13$ elements.

\emph{Which transversals are dependent?} Since $1,z,z^2,z^3$ are linearly independent over $\F_2$, a sum of entries of $\alpha$ vanishes exactly when it uses whole pairs, and an even number of them. So each zero-sum set of $L_2$ doubles:
\[
 \varnothing\mapsto\varnothing,\qquad
 \{1,2\}\mapsto\{1,2,3,4\},\qquad
 \{1,3\}\mapsto\{1,2,5,6\},\qquad
 \{2,3\}\mapsto\{3,4,5,6\}.
\]
By \cref{lem:form}(b), the dependent transversals of $M_2$ are those of $L_2$, with each leg doubled (\cref{fig:fano}).

\emph{Why is $M_2$ orientable?} These four sets are balanced, so $M_2$ is orientable by \cref{lem:relax}.

\emph{Why only characteristic $2$?} Each $i\in[6]$ lies in exactly two of the three nonempty sets, so
\[
 2\,x([6])=x(\{1,2,3,4\})+x(\{1,2,5,6\})+x(\{3,4,5,6\})
\]
for every vector $x$. This is~\eqref{eq:pY} for $L_2$, applied to the pair sums $x_1+x_2$, $x_3+x_4$, $x_5+x_6$. Since $[6]$ is not a zero-sum set of $\alpha$, \cref{prop:identity} shows that every field representing $M_2$ has characteristic $2$, and $M_2$ is representable over $\F_{16}$.

Explicitly, $M_2$ is the column matroid over $\F_{16}$ of the following matrix; in characteristic $2$, the vector $a_6=-(e_1+\cdots+e_5)$ equals $e_1+\cdots+e_5$.
\[
\bordermatrix{
 & t & a_1 & a_2 & a_3 & a_4 & a_5 & a_6 & b_1 & b_2 & b_3 & b_4 & b_5 & b_6 \cr
 & 0 & 1 & 0 & 0 & 0 & 0 & 1 & 1 & 0 & 0 & 0 & 0 & 1 \cr
 & 0 & 0 & 1 & 0 & 0 & 0 & 1 & 0 & 1 & 0 & 0 & 0 & 1 \cr
 & 0 & 0 & 0 & 1 & 0 & 0 & 1 & 0 & 0 & 1 & 0 & 0 & 1 \cr
 & 0 & 0 & 0 & 0 & 1 & 0 & 1 & 0 & 0 & 0 & 1 & 0 & 1 \cr
 & 0 & 0 & 0 & 0 & 0 & 1 & 1 & 0 & 0 & 0 & 0 & 1 & 1 \cr
 & 1 & 0 & 0 & 0 & 0 & 0 & 0 & z & 1+z & z^2 & 1+z^2 & z^3 & 1+z^3 \cr
}.
\]

\subsection{The doubling construction}\label{sec:doubling}

We prove \cref{thm:double} by doubling any spike $M_F(y)$, as in \cref{ex:smallest}.

\begin{definition}[Doubling]\label{def:double}
Let $F$ be a field, let $s\geq 3$, and let $y\in(F^\times)^s$. Let $K$ be an extension field of $F$ with elements $u_1,\ldots,u_s$ such that $1,u_1,\ldots,u_s$ are linearly independent over $F$. The \emph{doubling} of $y$ by $u_1,\ldots,u_s$ splits each $y_i$ into the pair $u_i$, $y_i-u_i$:
\begin{equation}\label{eq:alpha}
 \alpha=(u_1,\,y_1-u_1,\;\ldots,\;u_s,\,y_s-u_s)\in K^{2s}.
\end{equation}
\end{definition}

\begin{proposition}[Properties of doubling]\label{prop:double}
Let $\alpha$ be a doubling of $y\in(F^\times)^s$. Then every $\alpha_i$ is nonzero, and the zero-sum sets of $\alpha$ are the sets $P_J=\{2i-1,2i:i\in J\}$, where $J$ is a zero-sum set of $y$. The spike $M_K(\alpha)$, with $2s$ legs, is orientable, and it is representable in exactly the same characteristics as $M_F(y)$.
\end{proposition}

\begin{proof}
\emph{Zero-sum sets.} For $S\subseteq[2s]$, let $A=\{i:2i-1\in S\}$ and $B=\{i:2i\in S\}$. Then
\[
 \alpha(S)=\sum_{i\in A\setminus B}u_i-\sum_{i\in B\setminus A}u_i+y(B).
\]
Since $1,u_1,\ldots,u_s$ are linearly independent over $F$, this is zero exactly when $A=B$ and $y(B)=0$, that is, when $S=P_J$ for a zero-sum set $J$ of $y$. No set $P_J$ has one element, so every $\alpha_i$ is nonzero.

\emph{Orientability.} Every set $P_J$ is balanced (with $m=s$), so $M_K(\alpha)$ is orientable by \cref{lem:relax}.

\emph{Characteristics.} A field that represents $M_K(\alpha)$ also represents $M_F(y)$. Indeed, let $F'$ be a field that represents $M_K(\alpha)$. By \cref{lem:rep}, some $x'\in(F'^\times)^{2s}$ has the same zero-sum sets as $\alpha$. The pair sums $y'_i=x'_{2i-1}+x'_{2i}$ satisfy $y'(J)=x'(P_J)$, so, by the first part, $y'$ has the same zero-sum sets as $y$ (in particular, every $y'_i\neq 0$), and $F'$ represents $M_F(y)$ by \cref{lem:rep}.

Conversely, if a field $F'$ represents $M_F(y)$, then the field $F'(z)$ of rational functions, which has the same characteristic, represents $M_K(\alpha)$. Indeed, by \cref{lem:rep}, some $y'\in(F'^\times)^s$ has the same zero-sum sets as $y$. Since $1,z,\ldots,z^s$ are linearly independent over $F'$, we can double $y'$ by $z,z^2,\ldots,z^s$. By the first part, this doubling has the same zero-sum sets as $\alpha$, so $F'(z)$ represents $M_K(\alpha)$ by \cref{lem:rep}.
\end{proof}

\begin{proof}[Proof of \cref{thm:double}]
Exchanging the labels $a_i$ and $b_i$ on some legs, we may assume that $T_\varnothing=\{a_1,\ldots,a_s\}$ is dependent in $N$. Let $F$ be a field that represents $N$. By \cref{lem:rep}, $N=M_F(y)$ for some $y\in(F^\times)^s$. In the field $K=F(z)$ of rational functions, the elements $1,z,\ldots,z^s$ are linearly independent over $F$; let $\alpha$ be the doubling of $y$ by $z,z^2,\ldots,z^s$. By \cref{prop:double}, $M_K(\alpha)$ is an orientable spike with $2s$ legs that is representable in exactly the same characteristics as $N$.
\end{proof}

\begin{proof}[Proof of \cref{thm:main}]
Take $F=\F_p$ and $y=(1,\ldots,1)$, so that $M_F(y)=L_p$. Let $K=\F_{p^{s+1}}$, and choose an $\F_p$-basis $1,u_1,\ldots,u_s$ of $K$. The doubling of $y$ by $u_1,\ldots,u_s$ is $\alpha=(u_1,1-u_1,\ldots,u_s,1-u_s)$, and we set $M_p=M_K(\alpha)$. The spike $M_p$ has $2s=2p+2$ legs, so it has rank $2p+2$ and $4p+5$ elements. It is representable over $K=\F_{p^{p+2}}$. By \cref{prop:double}, it is orientable and, like $L_p$, representable only in characteristic $p$. For $p=2$ and $u_i=z^i$, this is the matroid $M_2$ of \cref{ex:smallest}.
\end{proof}

\section{Some small examples}\label{sec:small}

The first counterexamples we found are spikes $N_p$ over the quadratic extension $\F_{p^2}$, for $p=5,7,11,13$. They motivated the construction of $M_p$ above. We found them by a SAT-solver search over all parameters of spikes over $\F_{p^2}$, encoded exactly.

For a row of \cref{tab:small}, let $2m$ be the length of $w$, let $\beta=(1,-1,\ldots,1,-1)$ as in \cref{sec:spikes}, let $K=\F_p[u]/(u^2-d)$, and put
\[
 \alpha_i=\beta_i(u+w_i)\quad(1\leq i\leq 2m),\qquad N_p=M_K(\alpha).
\]
Here the integers $\beta_i$ and $w_i$ are read in $\F_p$, and semicolons in the table separate the pairs $w_{2i-1},w_{2i}$. Each $d$ is a nonsquare modulo $p$, so $K$ is a field with $p^2$ elements, and every $\alpha_i$ is nonzero, because $u\notin\F_p$.

\begin{table}[ht]
\centering
\begin{tabular}{@{}clc@{}}
\toprule
$p$ & $w$ & $d$\\
\midrule
$5$  & $(0,0;\ 1,2;\ 1,2;\ 3,4)$ & $2$\\
$7$  & $(0,0;\ 1,3;\ 2,4;\ 3,5)$ & $3$\\
$11$ & $(0,0;\ 1,1;\ 2,2;\ 3,4;\ 4,8)$ & $2$\\
$13$ & $(0,3;\ 1,7;\ 2,8;\ 3,10;\ 4,12)$ & $2$\\
\bottomrule
\end{tabular}
\caption{The spikes $N_p$.}
\label{tab:small}
\end{table}

We first show that $N_p$ is orientable. Put $v_i=\beta_iw_i\in\F_p$, so that $\alpha_i=\beta_iu+v_i$. For $S\subseteq[2m]$ we get
\[
 \alpha(S)=\beta(S)\,u+v(S),
\]
where we read the integer $\beta(S)$ modulo $p$. Since $1,u$ is a basis of $K$ over $\F_p$, the set $S$ is a zero-sum set of $\alpha$ if and only if $p$ divides $\beta(S)$ and $v(S)=0$. In each row $m<p$, so $|\beta(S)|<p$, and the first condition says that $S$ is balanced. So every zero-sum set of $\alpha$ is balanced, and \cref{lem:relax} proves that $N_p$ is orientable.

We give identities that exclude all other characteristics. To shorten the displays, write $x(i_1,\ldots,i_k)$ for $x(\{i_1,\ldots,i_k\})=x_{i_1}+\cdots+x_{i_k}$. The following identities hold for every vector $x$, as one checks by comparing the coefficients of each $x_i$:
\begin{align}
 5\,x(1,4)={}&x(1,2)-x(2,3,5,6)+2\,x(1,2,3,4,6,7)\notag\\
 &-2\,x(2,5,7,8)+3\,x(1,4,5,8)-x(1,3,6,8),\label{eq:five}\\[2pt]
 7\,x(2,3)={}&x(1,2)-x(4,7)+2\,x(2,3,4,5)+3\,x(2,3,6,7)\notag\\
 &+x(2,5,7,8)+2\,x(1,3,4,8)-3\,x(1,4,5,6,7,8),\label{eq:seven}\\[2pt]
 11\,x(2,3)={}&3\,x(1,2,3,4)-2\,x(1,4,6,7)+3\,x(1,2,3,4,5,6)+6\,x(2,3,7,8)\notag\\
 &-2\,x(4,5,7,8)-2\,x(1,2,4,5,7,8)-x(1,4,6,7,8,9)\notag\\
 &+x(2,4,5,7,9,10)-x(1,3,8,10),\label{eq:eleven}\\[2pt]
 13\,x(1,10)={}&6\,x(1,2,5,10)+3\,x(1,4,8,9)-3\,x(5,6,7,8)+2\,x(4,5,9,10)\notag\\
 &+x(1,3,4,5,8,10)+4\,x(1,3,6,7,8,10)-x(1,2,4,5,6,7)\notag\\
 &-5\,x(2,3,4,5,8,9).\label{eq:thirteen}
\end{align}
For each $p$, every set $S$ on the right side of the identity is balanced and has $v(S)=0$ in $\F_p$, so it is a zero-sum set of $\alpha$. For example, for $p=5$ and $S=\{1,4,5,8\}$ we get $v(S)=0-2+1-4=-5=0$ in $\F_5$. The set $S_0$ on the left is balanced, and $\alpha(S_0)=v(S_0)$ equals $3$, $1$, $1$, $1$ for $p=5,7,11,13$, so $S_0$ is not a zero-sum set. So \cref{prop:identity} shows that every field representing $N_p$ has characteristic $p$.

\section{Questions}\label{sec:questions}

How small can a counterexample be? Our smallest, $M_2$, has $13$ elements and rank $6$.

\begin{question}\label{q:size}
What is the smallest number of elements of an orientable matroid that is representable over a finite field but not in characteristic zero? Is there such a matroid of rank $3$?
\end{question}

Kahn proved that for every finite set $P$ of primes, some matroid is representable in exactly the characteristics in $P$~\cite{Kahn1982}.

\begin{question}\label{q:sets}
For which finite sets $P$ of primes is some orientable matroid representable in exactly the characteristics in $P$?
\end{question}

By \cref{thm:double}, for a nonempty finite set $P$ of primes, it is enough to find a spike with a dependent transversal that is representable in exactly the characteristics in $P$.

We can also consider different types of representations. A matroid is \emph{algebraic} over a field $F$ if we can label its elements by elements of an extension field of $F$ so that the independent sets are the algebraically independent sets. Every matroid representable over $F$ is algebraic over $F$, and every matroid algebraic in characteristic zero is representable in characteristic zero~\cite[Proposition~6.7.11]{Oxley2011}. So $M_p$ is algebraic in characteristic $p$ and not in characteristic zero. Lindstr\"om proved that $L_p$ is algebraic only in characteristic $p$~\cite{Lindstrom1985}.

\begin{question}\label{q:algebraic}
Is $M_p$ algebraic over a field of positive characteristic different from $p$?
\end{question}

\acknowledgements
I am grateful to Chris Eur for pointing me to the problem. I enjoyed reading parts of Rutger Campbell's dissertation~\cite{Campbell2020}, which inspired much of this work. I am also grateful to Anouk Brose for useful comments.

\printbibliography

\clearpage

\end{document}